\documentclass[12pt]{article}
\usepackage[amsmath,cleveref]{e-jc}
\usepackage{comment}

\newif\ifarxiv
\arxivtrue          

\ifarxiv

  \hypersetup{
    colorlinks=true,
    linkcolor=blue,
    citecolor=blue,
    urlcolor=blue
  }

  \makeatletter

  \def\the@dateline{}

  \renewcommand{\ps@plain}{%
    \renewcommand{\@oddhead}{}%
    \renewcommand{\@evenhead}{}%
    \renewcommand{\@oddfoot}{\hfil\thepage\hfil}%
    \renewcommand{\@evenfoot}{\hfil\thepage\hfil}%
  }

  \makeatother
\else

  \dateline{Sep 13, 2026}{Jan 1, 2027}{TBD}

  \Copyright{The authors. Released under the CC BY-ND license
  (International 4.0).}

\fi

\usepackage{graphicx}
\usepackage{amsmath}
\usepackage{amsfonts}
\usepackage{amsopn}
\usepackage{enumerate}
\usepackage{color}
\usepackage{mathtools}
\usepackage{mathrsfs}
\usepackage{bbm}
\usepackage{bm}
\usepackage{yhmath}
\usepackage[numbers]{natbib}
\usepackage[dvipsnames]{xcolor}

\newcommand{\ar}{\mathrm{ar}}


\title{A Combinatorial Realisation of a Gamma-Ratio Sequence: OEIS A347855}

\author{Hisanori Oshima\authornote{1}
\and
Saki Otsuki\authornote{2}
\and
Yuya Murakami\authornote{3}
}

\authortext{1}{Department of Physics, University of Warwick, Coventry, CV4 7AL, United Kingdom
   (\email{Hisanori.Oshima@warwick.ac.uk}).}
\authortext{2}{Independent Researcher, Tokyo, Japan (\email{tomoon84pn@gmail.com}).}
\authortext{3}{Independent Researcher, Tokyo, Japan (\email{yakframe@gmail.com}).}

\begin{document}

\maketitle


\begin{abstract}
For integral factorial-ratio sequences, a natural question is whether their terms admit combinatorial interpretations.
In this paper, we give a positive combinatorial realisation of the gamma-ratio sequence $(a_n)_{n\geq0}$ recorded as
OEIS A347855, whose subsequence $(a_{3m})_{m\geq0}$ is one of the fifty-two sporadic integral factorial ratios in Bober's classification.
We construct a class of leaf-pointed enriched plane trees defined by finitely many local rules independent of $n$, and prove that $a_n$ counts the trees with $n$ edges.
Using the cycle lemma, we express the number of these trees as $[z^n]A(z)^n$ for an explicit $\mathbb{N}$-algebraic series $A(z)$, and then identify these coefficients with the gamma ratio.
We also show that the generating functions of both A347855 and its sporadic factorial-ratio subsequence are $\mathbb{N}$-algebraic.
\end{abstract}

\tableofcontents

\section{Introduction}\label{sec:Introduction}
A classical criterion of Landau~\cite{Landau1900Sur} gives a necessary and sufficient condition for the factorial ratio
\[
    \frac{(u_1n)!\cdots(u_rn)!}{(v_1n)!\cdots(v_sn)!},
    \qquad u_i,v_j\in\mathbb{Z}_{>0},
\]
to be integral for every positive integer $n$.
We assume that common factorial factors have been cancelled.
A factorial ratio is called \emph{balanced} if
$\sum_i u_i=\sum_j v_j$ and \emph{primitive} if
$\gcd(u_1,\ldots,u_r,v_1,\ldots,v_s)=1$.
The classification of primitive integral factorial ratios is particularly tractable in the balanced height-one case, $s-r=1$.
Studying the equivalent classification problem in terms of step functions, Vasyunin~\cite{Vasyunin02System} found
several infinite families together with fifty-two sporadic
solutions, and conjectured that this list was complete.
Bober~\cite{Bober09Factorial} subsequently proved
Vasyunin's completeness conjecture and obtained the complete classification of the corresponding factorial ratios: three infinite families and fifty-two sporadic cases.
Bober's proof relies on the observation of Rodriguez-Villegas~\cite{villegas07Integral} that,
in the balanced height-one case, integrality of a factorial ratio is equivalent to algebraicity of
the associated hypergeometric series.
This equivalence allowed Bober to apply the Beukers--Heckman classification of finite hypergeometric monodromy~\cite{Beukers89Monodromy}.
For further developments on integral factorial ratios, see, for example, Ref.~\cite{soundararajan22integral}.

Although these results settle the integrality problem for
primitive balanced height-one factorial ratios, they leave open a question concerning their underlying structure: what, if anything, do these integers count?
At the elementary level, the point is familiar.
The integrality of a binomial coefficient can of course be established arithmetically, but its interpretation as the number of subsets of a given size reveals a combinatorial structure not apparent from the factorial formula itself.
Combinatorial interpretations are also known for certain
specialisations of less elementary factorial ratios, such as the super-Catalan numbers~\cite{gheorghiciuc20supercatalan}.

This question arises in several forms in the literature.
For example, Warnaar and Zudilin~\cite{Warnaar25Qrious} note that no combinatorial interpretation is known for the $q$-analogues of the factorial ratios arising from two of Bober's three infinite families.
The combinatorial nature of integral factorial ratios has also been raised explicitly as a problem by Borisov~\cite[Sec.~4]{borisov08quotient}.
Beyond the question of what a sequence counts, one may ask whether it admits a finite positive recursive specification.
In this respect, $\mathbb{N}$-algebraicity of the generating function is of particular interest.
Bousquet-Mélou~\cite[Sec.~3.6.5]{BousquetMelou06Rational} asked whether algebraic generating functions of factorial-ratio sequences are \(\mathbb N\)-algebraic and whether the sequences count interesting objects.

Against this background, we study the gamma-ratio sequence
\begin{equation}
    a_n=\frac{\Gamma(4n+1)\Gamma(1+n/3)}
    {\Gamma(2n+1)\Gamma(n+1)\Gamma(1+4n/3)},\qquad n\geq0,
    \label{eq:A347855}
\end{equation}
recorded as OEIS A347855~\cite{OEIS_A347855}.
Here, $\Gamma(\cdot)$ denotes the gamma function.
Its subsequence at indices divisible by three,
\begin{equation}
    a_{3m}=\frac{(12m)!\,m!}{(6m)!(4m)!(3m)!},
    \label{eq:bober1st}
\end{equation}
is one of the fifty-two sporadic cases in Bober's classification~\cite{Bober09Factorial,OEIS_A295431}.
While the integrality of the subsequence $(a_{3m})_{m\geq0}$ is already established by Bober's classification, Bala~\cite{Bala16Some} conjectured that the full sequence $(a_n)_{n\geq0}$ is integral.
This conjecture has recently been proved by Blanco G\'omez~\cite[Corollary 1.5]{Gomez26Supercongruences}.
For completeness, Appendix~\ref{app:An independent arithmetic route to bare integrality} provides an independent arithmetic proof of the integrality of $(a_n)_{n\geq0}$, without relying on the combinatorial construction below.
Our main concern, however, is whether the entire gamma-ratio sequence $(a_n)_{n\geq0}$ admits a positive combinatorial realisation.

\begin{theorem}
\label{thm:intro-main}
There is a class $\mathcal{L}$ of leaf-pointed enriched plane trees defined by finitely many local rules independent of $n$.
Let $\mathcal{L}_n$ denote the set of trees in $\mathcal{L}$ with $n$ edges.
Then, 
\begin{align}
    |\mathcal{L}_n|
    = \frac{\Gamma(4n+1)\Gamma(1+n/3)}{\Gamma(2n+1)\Gamma(n+1)\Gamma(1+4n/3)}
\end{align}
for every $n\geq0$.
\end{theorem}

In particular, restricting the same class to trees
with $3m$ edges gives a combinatorial realisation
of the sporadic factorial ratio
\[
    |\mathcal L_{3m}|
    =\frac{(12m)!\,m!}{(6m)!(4m)!(3m)!}.
\]
The same local rules also account for the intermediate
values $a_{3m+1}$ and $a_{3m+2}$.

In our construction, each vertex of a tree carries a local
object called a node type, whose arity is the number of children to be attached to it.
Let $A(z)$ be the generating function of these node types, with $z$ marking their arity.
Our construction yields the relations
\[
    A(0)=1,\qquad a_n=[z^n]A(z)^n\quad(n\geq1).
\]
For any prescribed sequence $(a_n)_{n\geq1}$ over $\mathbb{Q}$, these relations uniquely determine the formal power series $A(z)=1+\sum_{k\geq1}A_kz^k$.
Indeed, the coefficient $[z^n]A(z)^n$ is the sum of
$nA_n$ and a polynomial in $A_1,\ldots,A_{n-1}$.
Thus, the coefficients $A_n$ can be determined successively
from the given values $a_n$.

However, the existence of such a formal power series $A(z)$
does not guarantee that its coefficients are nonnegative
integers, let alone that it is $\mathbb{N}$-algebraic.
For A347855, we give an explicit finite positive recursive
specification of the node types, which establishes the $\mathbb{N}$-algebraicity of $A(z)$.
By assembling these node types into leaf-pointed enriched
plane trees, we obtain a combinatorial realisation of A347855.
This construction also implies the $\mathbb{N}$-algebraicity of the generating function of the sequence itself,
\[
    F(x)=\sum_{n\geq0}a_nx^n,
\]
as shown in Corollary~\ref{cor:F-N-algebraic}.
In particular, this confirms the conjecture in the OEIS entry~\cite{OEIS_A347855} that $F(x)$ is algebraic.
By a closure property of $\mathbb{N}$-algebraic series,
the generating function of the subsequence $(a_{3m})_{m\geq0}$ is also $\mathbb{N}$-algebraic
(Corollary~\ref{cor:three-section}).
Thus, for this sporadic factorial ratio, our results provide an affirmative answer to the questions raised by Bousquet-Mélou~\cite[Sec.~3.6.5]{BousquetMelou06Rational}.

The paper is organised as follows.
Section~\ref{sec:Components of combinatorial objects} defines the leaf-pointed trees and determines the generating functions of their local components.
Section~\ref{sec:Bijection between balanced words and leaf-pointed trees} constructs a bijection between balanced node-type words and leaf-pointed trees.
The proof passes through {\L}ukasiewicz paths and a cycle-lemma argument, and yields the coefficient formula used in the final identification.
Section~\ref{sec:Identification with the Gamma ratio} identifies this counting sequence with Eq.~\eqref{eq:A347855} and states its algebraic and arithmetic consequences.
Section~\ref{sec:Discussion and outlook} summarises the main results and discusses some open questions.
Appendix~\ref{app:An independent arithmetic route to bare integrality} gives independent arithmetic proofs of
the integrality of $(a_n)_{n\geq0}$ and the divisibility
$3^n\mid a_n$ whenever $3\nmid n$.

\section{Components of combinatorial objects}
\label{sec:Components of combinatorial objects}

The objects counted in this paper are plane trees whose vertices are decorated by local objects called \textit{node types}.
A node type is built in two layers: a \textit{core}, which is a labelled lattice path, together with up to four optional slots.
In Sec.~\ref{subsec:Cores, node types, and their generating functions}, we define these local objects and determine their generating functions.
In Sec.~\ref{subsec:A-enriched plane trees and leaf-pointing}, we assemble them into leaf-pointed trees.

\subsection{Cores, node types, and their generating functions}
\label{subsec:Cores, node types, and their generating functions}

Each local object considered below has a finite, linearly ordered list of \textit{slots}, to which children will later be attached.
The number of slots of a local object is called its \textit{arity}, $\ar (\cdot)$.
If a class of local objects contains only finitely many objects of each arity, we record it by its arity generating function,
\begin{align}
    Q(z)=\sum_{r\geq0} q_r z^r,
\end{align}
where $q_r$ is the number of objects of arity $r$.
Throughout the paper, the variable $z$ records arity, and we often suppress the argument $z$ when no ambiguity arises.

\begin{definition}[Cores]
\label{def:cores}
We consider finite lattice paths starting at the origin whose steps are the up-step $U=(\tfrac12,1)$, the down-step $D=(\tfrac12,-1)$, and the four labelled horizontal steps $H_\lambda=(1,0)$ with $\lambda\in\{a,b,c,d\}$.
We identify such a path with the word formed by its steps, read from left to right; a \textit{factor} of a word is a block of consecutive letters.
A \textit{Motzkin excursion} is such a path that never goes below height $0$ and ends at height $0$; the empty path $\varepsilon$ is also regarded as a Motzkin excursion.
A \textit{core} is a Motzkin excursion containing neither $H_aH_b$ nor $H_bU$ as a factor, that is, one in which no step $H_a$ is immediately followed by $H_b$ and no step $H_b$ is immediately followed by $U$.
Let $\mathcal{C}$ denote the class of cores.
\end{definition}

\begin{figure}[tb]
  \centering
  \includegraphics[width=0.85\linewidth]{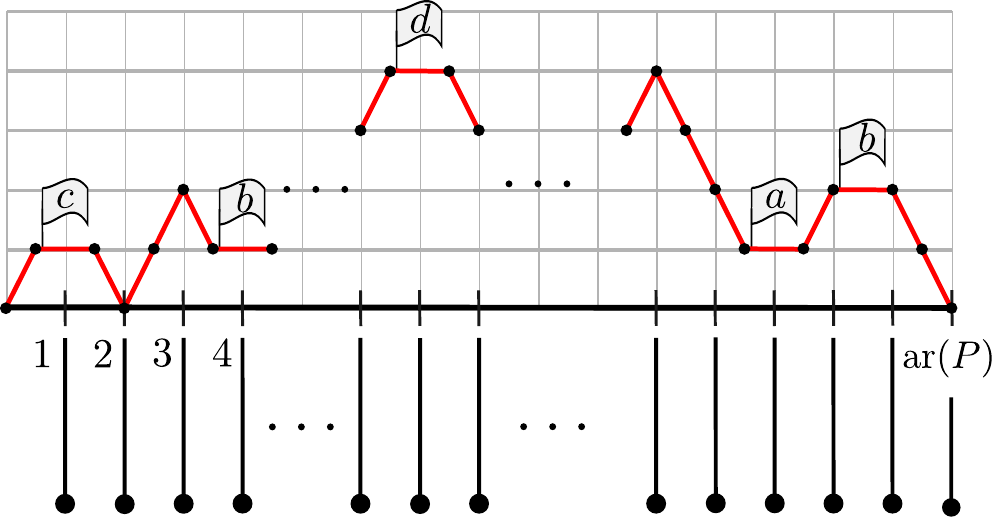}
  \caption{An example of a core. Each horizontal step carries one of the four labels $a,b,c,d$.
  The black dots below the path are its ordered slots, one for each unit of horizontal span; a core contains neither $H_aH_b$ nor $H_bU$ as a factor.}
  \label{fig:f-Motzkin}
\end{figure}

For a core $P$, write $\#U(P)$ and $\#D(P)$ for the numbers of up- and down-steps of $P$, and $\#H(P)$ for the total number of horizontal steps of $P$, irrespective of their labels.
Let the arity of $P$ be the horizontal span of $P$, that is, the $x$-coordinate of its endpoint.
Since $P$ ends at height $0$, we have $\#U(P)=\#D(P)$, and hence,
\begin{align}
    \ar (P) = \#H(P) + \frac12\#U(P) + \frac12\#D(P) = \#H(P) + \#U(P).
\end{align}
Thus, $\ar (P)$ is a nonnegative integer.
A core $P$ has $\mathrm{ar}(P)$ ordered slots, one at each integer horizontal coordinate $1,\ldots,\mathrm{ar}(P)$, as illustrated in Fig.~\ref{fig:f-Motzkin}.

If we remove the restrictions on the two forbidden factors, cores correspond to the $4$-coloured Motzkin paths, in which each horizontal step carries one of four colours; such paths have been studied extensively (see, for example, Refs.~\cite{sapounakis2004k, sapounakis2005counting,Barcucci26random}).
Cores differ from them in two respects: two local factors are forbidden, and a path is weighted by its horizontal span, in which each up- or down-step contributes $1/2$, rather than by its number of steps.

\begin{lemma}
\label{lem:core-local-finiteness}
For every $r\geq0$, there are only finitely many cores of arity $r$.
\end{lemma}

\begin{proof}
Let $P$ be a core of arity $r$.
Then, $r=\#H(P)+\#U(P)$, so $0\leq \#U(P)\leq r$, and $P$ has
\begin{align}
    \#H(P) + 2\#U(P) = r + \#U(P) \leq 2r
\end{align}
steps.
There are only finitely many step sequences of length at most $2r$, and each horizontal step has only four possible labels.
The two forbidden-factor conditions merely select a subset of these finitely many paths.
Hence, there are finitely many cores of arity $r$.
\end{proof}

By Lemma~\ref{lem:core-local-finiteness}, the arity generating function of $\mathcal{C}$ is well defined, and we denote it by
\begin{align}
    C(z)=\sum_{r\geq0} C_r z^r,
\end{align}
where $C_r$ is the number of cores of arity $r$.

We now determine $C(z)$ from a positive, unambiguous decomposition of $\mathcal C$.
We abbreviate the horizontal step $H_\lambda$ to $\lambda$, and use regular-expression notation for classes of words.
Juxtaposition denotes concatenation, $\mathcal X\mid\mathcal Y$ denotes union, and $\mathcal X^*$ denotes the class of all finite concatenations of words from $\mathcal X$, including the empty word.
A single step also denotes the class consisting of the corresponding one-letter word, and $\{a,c,d\}$ denotes the class of the three one-letter words $a$, $c$, $d$.

Let $\mathcal W\subset\mathcal C$ denote the class of \textit{horizontal cores}, that is, cores consisting only of horizontal steps.
Since such a core contains no up-step, $\mathcal W$ is the class of words over $\{a,b,c,d\}$ containing no factor $ab$, including the empty word.
A word over $\{a,b\}$ contains no factor $ab$ if and only if it lies in $b^*a^*$, and such a word factorises uniquely as $b^ia^j$.
Cutting a word in $\mathcal W$ at each occurrence of $c$ or $d$ therefore gives the unambiguous description
\begin{equation}
\label{eq:horizontal-language}
    \mathcal W=b^*a^*\bigl((c\mid d)\,b^*a^*\bigr)^*.
\end{equation}
Let $E(z)$ be the common arity generating function of $a^*$ and $b^*$, and let $W(z)$ be the arity generating function of $\mathcal W$.
Each horizontal step contributes one unit of arity, so $b^*a^*$ has arity generating function $E(z)^2$. Equation~\eqref{eq:horizontal-language} then gives
\begin{equation}
\label{eq:horizontal-series}
    E=\sum_{i\geq0}z^i=(1-z)^{-1},\qquad W=E^2+2zE^2W,
\end{equation}
and hence, $W=(1-4z+z^2)^{-1}$.

Now let $P\in\mathcal C\setminus\mathcal W$.
Then $P$ has a first up-step, and $P$ factorises uniquely as
\begin{equation*}
    P=X\,U\,P_1\,D\,P_2,
\end{equation*}
where $X$ is the horizontal prefix preceding the first up-step, $D$ is the first down-step after this up-step that returns the path to the height it had before the up-step, $P_1$ is the subpath strictly between them, and $P_2$ is the remaining suffix.
Shifting $P_1$ downwards by one unit gives a Motzkin excursion, while $P_2$ is already a Motzkin excursion.
Every factor of $X$, $P_1$, or $P_2$ is a factor of $P$, so $X\in\mathcal W$ and $P_1,P_2\in\mathcal C$.
Since $P$ contains no factor $bU$, the prefix $X$ is either empty or of the form $X=X'\lambda$ with $X'\in\mathcal W$ and $\lambda\in\{a,c,d\}$.

Conversely, let $X'\in\mathcal W$, $\lambda\in\{a,c,d\}$, and $P_1,P_2\in\mathcal C$.
We claim that $UP_1DP_2$ and $X'\lambda UP_1DP_2$ are cores.
They are clearly Motzkin excursions.
The only forbidden factors, $ab$ and $bU$, begin with $a$ or $b$ and end with $b$ or $U$.
Consider a factor of length two that straddles one of the junctions.
At the junctions $X'\mid \lambda$ and $P_1\mid D$, its second letter is $\lambda$ or $D$, never $b$ or $U$.
At the junction $\lambda\mid U$, its first letter is $\lambda\neq b$, and $aU$ is allowed.
At the junctions $U\mid P_1$ and $D\mid P_2$, its first letter is $U$ or $D$.
Hence, no forbidden factor is created.
We therefore obtain the disjoint decomposition
\begin{equation}
\label{eq:positive-core-specification}
    \mathcal C=\mathcal W
    \sqcup U\mathcal C D\mathcal C
    \sqcup\mathcal W\{a,c,d\}\,U\mathcal C D\mathcal C,
\end{equation}
in which every core has exactly one representation.
Each horizontal step contributes one unit of arity, and the pair $U$, $D$ together contributes one unit.
Equation~\eqref{eq:positive-core-specification} therefore gives
\begin{equation}
\label{eq:C-positive}
    C=W+zC^2+3z^2WC^2,
\end{equation}
in which all coefficients are nonnegative integers.
Eliminating $W=(1-4z+z^2)^{-1}$ yields the algebraic form
\begin{equation}
\label{eq:C}
    (1-4z+z^2)C(z)=1+z(1-z+z^2)C(z)^2,
\end{equation}
which will be used in Sec.~\ref{sec:Identification with the Gamma ratio}.
Since the empty core is unique, $C(0)=1$.

\begin{figure}[tb]
  \centering
  \includegraphics[width=0.95\linewidth]{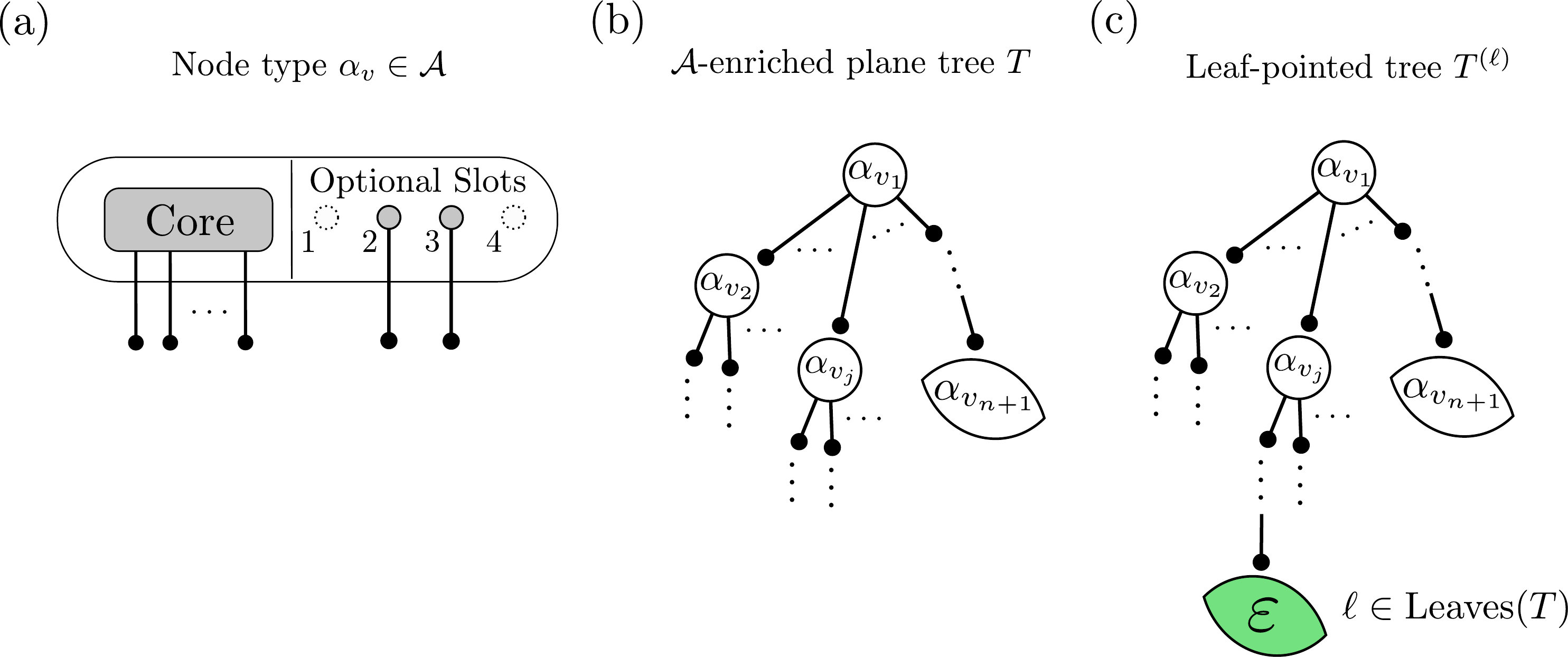}
  \caption{
  (a) An example of a node type $\alpha_v=(P,S)\in\mathcal{A}$, consisting of a core $P$ and a subset $S\subseteq\{1,2,3,4\}$ of optional slots.
  A solid grey circle with a downward slot edge indicates an element of $S$, whereas an open dotted circle indicates an element of $\{1,2,3,4\}\setminus S$.
  In the example shown, $S=\{2,3\}$.
  (b) An $\mathcal{A}$-enriched plane tree $T$ with $n$ edges, whose vertices $v_1,\ldots,v_{n+1}$ are indexed in preorder (see Definition~\ref{def:Rooted plane trees}).
  Each vertex $v$ carries a node type $\alpha_v\in\mathcal{A}$, whose arity equals the number of ordered children of $v$.
  (c)~A leaf-pointed tree $T^{(\ell)}$ with $n$ edges.
  The pointed leaf $\ell$ is highlighted in green; as does every leaf, it carries the unique node type $\varepsilon$ of arity $0$.
  }
  \label{fig:f-Trees}
\end{figure}

Node types, the second layer of local objects, are obtained from cores by adjoining up to four optional slots, as shown in Fig.~\ref{fig:f-Trees}(a).

\begin{definition}[Node types]
\label{def:node-types}
A \emph{node type} is a pair $(P,S)$ consisting of a core $P$ and a subset $S\subseteq\{1,2,3,4\}$.
For each $s\in S$, the node type has one additional slot, called an \emph{optional slot} of the node type, indexed by $s$.
The slots of $(P,S)$ are the $\ar (P)$ slots of $P$, in their left-to-right order, followed by the optional slots in increasing order of their indices; see Fig.~\ref{fig:f-Trees}(a).
In particular, the arity of $(P,S)$ is $\ar (P)+|S|$.
Let $\mathcal A$ denote the class of node types.
\end{definition}

\begin{corollary}
\label{cor:node-type-local-finiteness}
For every $r\geq0$, there are only finitely many node types of arity $r$.
More precisely, the number $A_r$ of node types of arity $r$ is
\begin{equation}
\label{eq:A-coefficients}
    A_r=\sum_{j=0}^{\min\{4,r\}}\binom{4}{j}C_{r-j}.
\end{equation}
\end{corollary}

\begin{proof}
A node type $(P,S)$ of arity $r$ with $|S|=j$ consists of one of the $\binom4j$ subsets $S$ of size $j$ and a core $P$ of arity $r-j$.
This gives Eq.~\eqref{eq:A-coefficients}, and each term is finite by Lemma~\ref{lem:core-local-finiteness}.
\end{proof}

By Corollary~\ref{cor:node-type-local-finiteness}, the arity generating function of $\mathcal A$ is well defined; we denote it by
\begin{equation}
    A(z)=\sum_{r\geq0}A_rz^r.
\end{equation}
Equation~\eqref{eq:A-coefficients} is equivalent to
\begin{equation}
\label{eq:A}
    A(z)=(1+z)^4C(z),
\end{equation}
each of the four optional slots contributing a factor $1+z$.
The first few terms of $A(z)$ are
\begin{equation}
    A(z)=1+9z+54z^2+325z^3+2160z^4+15579z^5+\cdots.
\end{equation}
For example, $A_1=C_1+4C_0=5+4=9$:
there are five cores of arity $1$, namely
$H_a,H_b,H_c,H_d,UD$, and four ways to add one optional
slot to the empty core.

We now show that the positive recursive structure of
our construction leads to the $\mathbb N$-algebraicity
of $C(z)$ and $A(z)$.
We recall the notion of $\mathbb N$-algebraicity used in this paper; see \cite[Section~3.2]{BousquetMelou06Rational}.
Here and throughout, $\mathbb{N}=\{0,1,2,\ldots\}$.
Consider a system of equations
\begin{equation*}
    Y_i=\Pi_i(t,Y_1,\dots,Y_m),\qquad 1\leq i\leq m,
\end{equation*}
where each $\Pi_i$ is a polynomial with integer coefficients.
The system is \emph{proper} if each $\Pi_i$ has zero constant term and contains no term $cY_j$ with $c\in\mathbb Z$.
It is \emph{positive} if all coefficients of the $\Pi_i$ are nonnegative.
A proper system has a unique solution in formal power series with zero constant terms \cite[Theorem~3.4]{BousquetMelou06Rational}, called its \emph{canonical solution}.
A series $G(t)$ with coefficients in $\mathbb N$ is \emph{$\mathbb N$-algebraic} if $G-G(0)$ is the first component of the canonical solution of some proper positive system \cite[Definition~3.5]{BousquetMelou06Rational}.
Since the unknowns may be reordered, the requirement that $G-G(0)$ be the first component is equivalent to requiring that it be some component.

\begin{proposition}
\label{prop:N-algebraic}
The series $C(z)$ and $A(z)$ are $\mathbb N$-algebraic.
\end{proposition}

\begin{proof}
We rewrite Eqs.~\eqref{eq:horizontal-series}, \eqref{eq:C-positive}, and~\eqref{eq:A} as a polynomial system with nonnegative integer coefficients.
Our aim is to express each of $E$, $W$, $C$, and $A$ as $1$ plus $z$ times a polynomial in $z,E,W,C,A$ with such coefficients.

Since $E=(1-z)^{-1}$, we have $E=1+zE$.
Substituting $(1+zE)^2$ for the first $E^2$ in $W=E^2+2zE^2W$ gives
\begin{equation*}
    W=1+z\bigl(2E+zE^2+2E^2W\bigr).
\end{equation*}
Equations~\eqref{eq:C-positive} and~\eqref{eq:A} are not yet of this form, since their right-hand sides contain $W$ and $(1+z)^4C$, respectively, without a factor $z$.
We substitute the equation for $W$ into Eq.~\eqref{eq:C-positive}, and then the resulting equation for $C$ into Eq.~\eqref{eq:A}.
With
\begin{equation*}
    M=2E+zE^2+2E^2W+C^2+3zWC^2,
\end{equation*}
we obtain the system
\begin{equation}
\label{eq:local-system}
\begin{aligned}
    E&=1+zE,\\
    W&=1+z\bigl(2E+zE^2+2E^2W\bigr),\\
    C&=1+zM,\\
    A&=1+z\bigl(4+6z+4z^2+z^3+(1+z)^4M\bigr).
\end{aligned}
\end{equation}

Now write $E=1+E_+$, $W=1+W_+$, $C=1+C_+$, $A=1+A_+$, substitute into Eq.~\eqref{eq:local-system}, and subtract $1$ from each equation.
In the resulting system for $E_+$, $W_+$, $C_+$, $A_+$, every monomial on the right-hand sides contains $z$ and has a nonnegative integer coefficient.
This system is therefore proper and positive.
The series $E-1$, $W-1$, $C-1$, $A-1$ have zero constant terms and are a solution of this system, so by uniqueness they form its canonical solution.
Since $C$ and $A$ have coefficients in $\mathbb N$ by construction and $C(0)=A(0)=1$, both series are $\mathbb N$-algebraic.
\end{proof}

\subsection{\texorpdfstring{$\mathcal A$}{A}-enriched plane trees and leaf-pointing}\label{subsec:A-enriched plane trees and leaf-pointing}

We now assemble the node types defined above into plane trees.

\begin{definition}[Rooted plane trees]
\label{def:Rooted plane trees}
A \emph{rooted plane tree} $T$ is a finite rooted tree in which the children of each vertex $v$ are given in an order $v_1,v_2,\ldots,v_k$.
These local orders determine an order of all vertices of $T$, called the \emph{preorder}: the root is listed first, and then the subtrees rooted at $v_1,v_2,\ldots,v_k$ are listed recursively in preorder, in that order.
A vertex with no children is called a \emph{leaf}, and we write $\mathrm{Leaves}(T)$ for the set of leaves of $T$.\looseness=-1
\end{definition}

\begin{definition}[{\unboldmath$\mathcal{A}$}-enriched plane trees]
\label{def:A-enriched-plane-trees}
An \emph{$\mathcal A$-enriched plane tree} is a rooted plane tree $T$ together with a choice of node type $\alpha_v\in\mathcal A$ for every vertex $v$ of $T$, such that the arity of $\alpha_v$ equals the number of children of $v$.
The ordered children of $v$ are matched, in order, with the slots of $\alpha_v$; see Fig.~\ref{fig:f-Trees}(b).
\end{definition}

There is a unique node type of arity $0$.
Indeed, a node type $(P,S)$ has arity $\ar (P)+|S|$, so arity $0$ forces $P=\varepsilon$ and $S=\varnothing$.
We denote this node type $(\varepsilon,\varnothing)$ simply by $\varepsilon$.
Consequently, in an $\mathcal A$-enriched plane tree, a vertex carries the node type $\varepsilon$ if and only if it is a leaf.

We now add the pointing that defines the objects counted in this paper.

\begin{definition}[Leaf-pointed {\unboldmath$\mathcal{A}$}-enriched plane trees]
A \emph{leaf-pointed $\mathcal A$-enriched plane tree}, or simply a \emph{leaf-pointed tree}, is a pair consisting of an $\mathcal A$-enriched plane tree $T$ and a leaf $\ell\in\mathrm{Leaves}(T)$, called the \emph{pointed leaf}.
We denote it by $T^{(\ell)}$; see Fig.~\ref{fig:f-Trees}(c).
\end{definition}

Thus, an $\mathcal A$-enriched plane tree with $k$ leaves gives rise to $k$ distinct leaf-pointed trees.

For a rooted plane tree $T$, let $e(T)$ denote its number of edges.
We define the \emph{size} of a leaf-pointed tree $T^{(\ell)}$ by $e(T^{(\ell)}):=e(T)$.
Thus, a leaf-pointed tree of size $n$ has $n+1$ vertices.
For $n=0$, there is a unique leaf-pointed tree: the one-vertex tree, whose unique vertex is both the root and the pointed leaf and carries the node type $\varepsilon$.

Let $\mathcal{L}$ denote the class of all leaf-pointed trees, and let
\begin{equation*}
    \mathcal{L}_n=\{T^{(\ell)}\in\mathcal{L}:e(T)=n\}.
\end{equation*}

\begin{proposition}
\label{prop:L-finite}
For every $n\ge0$, the set $\mathcal{L}_n$ is finite.
\end{proposition}

\begin{proof}
There are only finitely many rooted plane trees with $n$ edges.
Each vertex of such a tree has at most $n$ children, and by Corollary~\ref{cor:node-type-local-finiteness} there are only finitely many node types of each arity.
Hence, each such tree admits only finitely many $\mathcal{A}$-enrichments.
Since every enriched tree has finitely many leaves, there are only finitely many choices of the pointed leaf.
Therefore $\mathcal{L}_n$ is finite.
\end{proof}

\section{Bijection between balanced words and leaf-pointed trees}\label{sec:Bijection between balanced words and leaf-pointed trees}

In this section, we introduce an auxiliary class of words built from node types and construct a bijection between these words and leaf-pointed trees.
This word representation allows us to express the number of objects in $\mathcal{L}_n$ directly in terms of the arity generating function $A(z)$.

\subsection{Balanced node-type words}
\label{subsec:balanced-words}

\begin{definition}[Node-type words]
A \emph{node-type word of length $n$} is a finite sequence $w=(\beta_1,\ldots,\beta_n)$ of node types $\beta_j\in\mathcal A$.
It is \emph{balanced} if
\begin{equation*}
    \sum_{j=1}^n\mathrm{ar}(\beta_j)=n.
\end{equation*}
Let $\mathcal B_n$ denote the set of balanced node-type words of length $n$.
\end{definition}

\begin{lemma}
\label{lem:balanced-word-count}
For every $n\geq0$,
\begin{equation*}
    |\mathcal B_n|=[z^n]A(z)^n.
\end{equation*}
\end{lemma}

\begin{proof}
By definition of the arity generating function, $A(z)=\sum_{\beta\in\mathcal A}z^{\mathrm{ar}(\beta)}$.
Hence
\begin{equation*}
    A(z)^n=\sum_{(\beta_1,\ldots,\beta_n)\in\mathcal A^n}z^{\mathrm{ar}(\beta_1)+\cdots+\mathrm{ar}(\beta_n)},
\end{equation*}
and the coefficient of $z^n$ is the number of node-type words of length $n$ with total arity $n$, that is, $|\mathcal B_n|$.
\end{proof}

\subsection{From leaf-pointed trees to balanced words}
\label{subsec:tree-to-word}

We now define a map from leaf-pointed trees to balanced words.
Let $T^{(\ell)}\in\mathcal L_n$, and list the node types of the vertices of $T$ in preorder as $(\gamma_1,\gamma_2,\ldots,\gamma_{n+1})$.
Let $i$ be the position of the pointed leaf $\ell$ in this list; since $\ell$ is a leaf, $\gamma_i=\varepsilon$.
We define
\begin{equation}
\label{eq:Phi}
    \Phi\bigl(T^{(\ell)}\bigr)=(\gamma_{i+1},\ldots,\gamma_{n+1},\gamma_1,\ldots,\gamma_{i-1}).
\end{equation}
In other words, regarding the preorder list as cyclically ordered, we cut it immediately after $\gamma_i$ and delete $\gamma_i$.

\begin{lemma}
\label{lem:tree-to-balanced}
For every $T^{(\ell)}\in\mathcal L_n$, the word $\Phi(T^{(\ell)})$ is a balanced node-type word of length $n$.
Hence, $\Phi$ is a well-defined map $\mathcal L_n\to\mathcal B_n$.
\end{lemma}

\begin{proof}
Since $T$ has $n$ edges, it has $n+1$ vertices, so $\Phi(T^{(\ell)})$ has length $n$.
The arity of the node type at each vertex equals its number of children.
Every edge of $T$ joins a parent to one of its children, so it is counted exactly once, at its parent, when the arities are summed over all vertices.
Hence, the total arity of $(\gamma_1,\ldots,\gamma_{n+1})$ is $n$.
Since $\mathrm{ar}(\gamma_i)=\mathrm{ar}(\varepsilon)=0$, deleting $\gamma_i$ does not change this sum, so $\Phi(T^{(\ell)})$ is balanced.
\end{proof}

\subsection{{\L}ukasiewicz paths and the cycle lemma}
\label{subsec:lukasiewicz-cycle}

\begin{figure}[tb]
  \centering
  \includegraphics[width=0.85\linewidth]{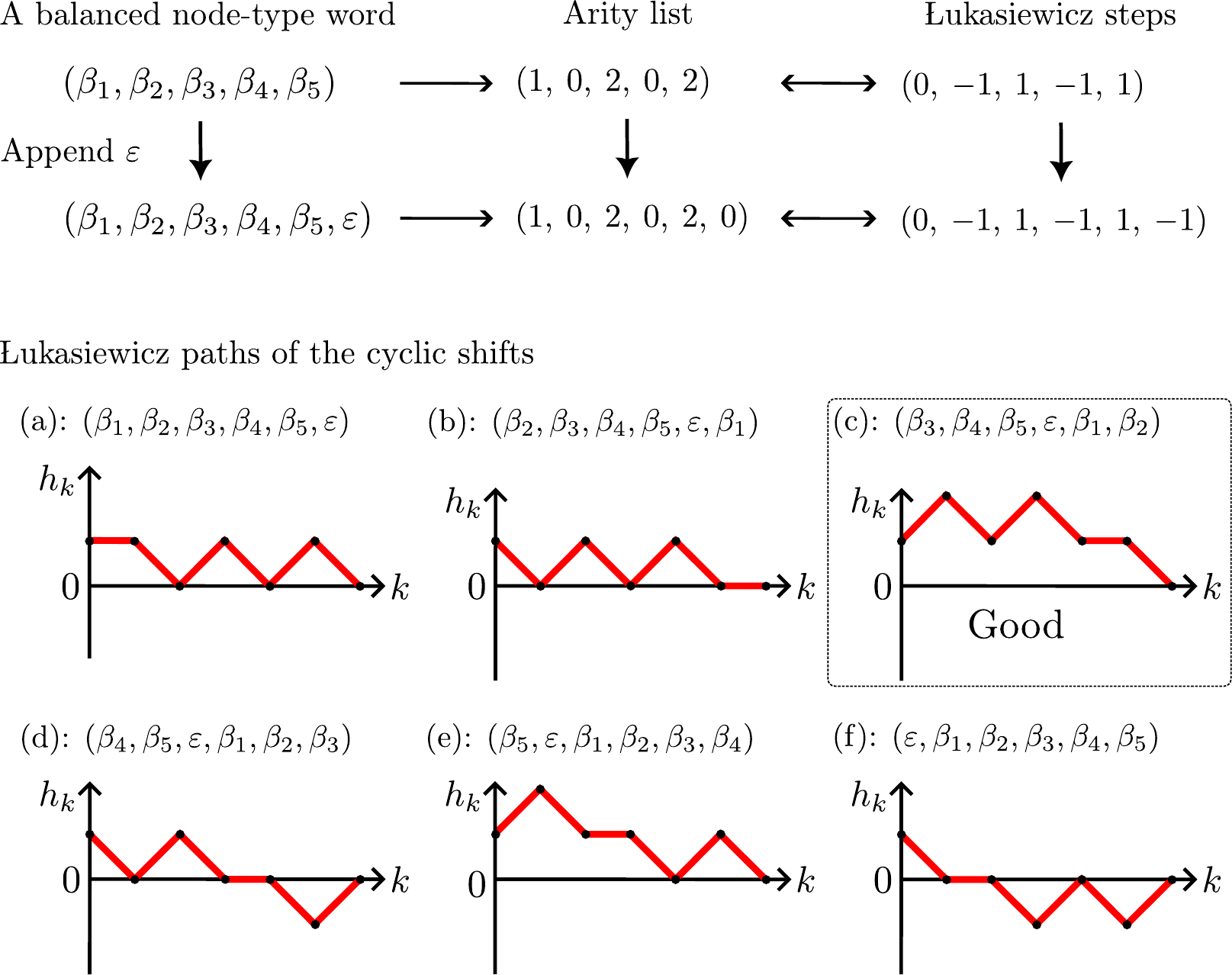}
  \caption{
  (Top) An example of a balanced node-type word, its arity list, and the corresponding {\L}ukasiewicz steps before and after appending the distinguished occurrence $\varepsilon$.
  (Bottom) (a)--(f): the {\L}ukasiewicz paths of the cyclic shifts $\widehat w_0,\ldots,\widehat w_5$ of the extended word.
  Exactly one shift, namely (c), is good: its path stays strictly above height $0$ until the final step and ends at height $0$.
  }
  \label{fig:f-Lukasiewicz}
\end{figure}

We now prepare the inverse construction, starting from a balanced node-type word.

For a node type $\beta\in\mathcal A$, define its \emph{{\L}ukasiewicz step} by $s(\beta)=\mathrm{ar}(\beta)-1$.
This is the standard increment used in the {\L}ukasiewicz encoding of plane trees; see, for example, Ref.~\cite{Flajolet09Analytic}.
Since every node type has nonnegative arity, $s(\beta)\geq-1$.
For a sequence $(\gamma_1,\ldots,\gamma_m)$ of node types, put
\begin{equation*}
    h_k=1+\sum_{j=1}^k s(\gamma_j)\qquad(0\leq k\leq m).
\end{equation*}
The \emph{{\L}ukasiewicz path} of the sequence $(\gamma_1,\ldots,\gamma_m)$ joins the points $(k,h_k)$ for $0\leq k\leq m$.

Let $w=(\beta_1,\ldots,\beta_n)\in\mathcal B_n$, and append one additional occurrence of $\varepsilon$, which we call the \emph{distinguished} occurrence, to obtain
\begin{equation*}
    \widehat w=(\beta_1,\ldots,\beta_n,\beta_{n+1}),\qquad\beta_{n+1}=\varepsilon.
\end{equation*}
For $0\leq\rho\leq n$, the \emph{$\rho$th cyclic shift} of $\widehat w$ is
\begin{equation*}
    \widehat w_\rho=(\beta_{\rho+1},\ldots,\beta_{n+1},\beta_1,\ldots,\beta_\rho).
\end{equation*}
In $\widehat w_\rho$, the distinguished occurrence of $\varepsilon$ is the entry coming from $\beta_{n+1}$.
Balancedness gives $\sum_{j=1}^n s(\beta_j)=0$, and $s(\varepsilon)=-1$, so the {\L}ukasiewicz steps of $\widehat w$ sum to $-1$.
Hence, the {\L}ukasiewicz path of every cyclic shift starts at $(0,1)$ and ends at $(n+1,0)$.

\begin{definition}[Good cyclic shift]
A cyclic shift of $\widehat w$ is \emph{good} if its {\L}ukasiewicz path satisfies $h_k>0$ for $0\leq k\leq n$.
\end{definition}

Figure~\ref{fig:f-Lukasiewicz} illustrates these definitions for a balanced node-type word of length five.

We use the following standard form of the cycle lemma~\cite{Flajolet09Analytic, dvoretzky1947problem}.

\begin{lemma}[Cycle lemma]
\label{lem:cycle}
Let $(d_1,\ldots,d_m)$ be a sequence of integers satisfying
\begin{equation*}
    d_j\geq -1,
    \qquad
    \sum_{j=1}^m d_j=-1.
\end{equation*}
For $0\leq\rho<m$, put $(d^{(\rho)}_1,\ldots,d^{(\rho)}_m)=(d_{\rho+1},\ldots,d_m,d_1,\ldots,d_\rho)$.
Then, there is a unique $\rho\in\{0,\ldots,m-1\}$ such that
\begin{equation*}
    1+\sum_{j=1}^k d^{(\rho)}_j>0
    \qquad (0\le k<m).
\end{equation*}
\end{lemma}

Applying Lemma~\ref{lem:cycle} to the step sequence $(s(\beta_1),\ldots,s(\beta_{n+1}))$ with $m=n+1$, we find a unique $\rho_0\in\{0,\ldots,n\}$ such that $\widehat w_{\rho_0}$ is good.

To reconstruct a plane tree from a sequence of node types, we use the following insertion rule.
We maintain an ordered list of \emph{open slots}, that is, positions at which a new vertex may be placed.
Initially, the list consists of a single root slot.
At each step, we create a new vertex carrying the next node type and place it in the first open slot.
That slot is then replaced, in order, by the slots of the new vertex.
Thus, if the current list is $(\sigma_1,\sigma_2,\ldots,\sigma_q)$ and the new vertex has slots $(\tau_1,\ldots,\tau_r)$, the list becomes $(\tau_1,\ldots,\tau_r,\sigma_2,\ldots,\sigma_q)$.
This step can be carried out only if the current list is nonempty.

\begin{lemma}
\label{lem:open-slots}
Let $(\gamma_1,\ldots,\gamma_m)$ be a sequence of node types, and let $0\leq k\leq m$.
Suppose that, starting with one root slot, the insertion rule can be applied successively to $\gamma_1,\ldots,\gamma_k$.
Then, the number of open slots after the $k$th insertion is $h_k$.
\end{lemma}

\begin{proof}
Initially, there is one open slot, in agreement with $h_0=1$.
Inserting a vertex carrying $\gamma_j$ removes one open slot and creates $\mathrm{ar}(\gamma_j)$ new ones, so the number of open slots changes by $\mathrm{ar}(\gamma_j)-1=s(\gamma_j)$.
Summing over $j\leq k$ gives $h_k$.
\end{proof}

\subsection{From balanced words to leaf-pointed trees}
\label{subsec:word-to-tree}

Let $w\in\mathcal B_n$, let $\rho_0$ be the unique index for which $\widehat w_{\rho_0}$ is good, and write $\widehat w_{\rho_0}=(\gamma_1,\ldots,\gamma_{n+1})$.
Starting with one root slot, we apply the insertion rule successively to $\gamma_1,\ldots,\gamma_{n+1}$.

We first show by induction that all $n+1$ insertions can be carried out.
Suppose that the first $k$ insertions have been carried out, where $0\leq k\leq n$.
By Lemma~\ref{lem:open-slots}, the number of open slots is $h_k$, and $h_k>0$ since $\widehat w_{\rho_0}$ is good.
Hence, the $(k+1)$st insertion can be carried out.
After all $n+1$ insertions, Lemma~\ref{lem:open-slots} gives
$h_{n+1}=0$, since the total step sum is $-1$.

The first vertex is placed in the root slot, and every later vertex occupies a slot of a vertex created earlier, which becomes its parent.
The result is therefore a rooted plane tree $T$ with $n+1$ vertices, and hence with $n$ edges.
Since no open slots remain, every slot of every vertex has been filled exactly once.
Thus, each vertex $v$ carrying $\gamma_j$ has exactly $\mathrm{ar}(\gamma_j)$ children, matched in order with the slots of $\gamma_j$, and $T$ is an $\mathcal A$-enriched plane tree.
Moreover, each new vertex is placed in the first open slot, and its own slots are placed before all remaining open slots.
Hence, the vertices are created in preorder, and $(\gamma_1,\ldots,\gamma_{n+1})$ is the preorder list of the node types of $T$.

Finally, let $\ell$ be the vertex carrying the distinguished occurrence of $\varepsilon$.
Since $\mathrm{ar}(\varepsilon)=0$, the vertex $\ell$ is a leaf.
We define $\Psi(w)=T^{(\ell)}$.
This gives a well-defined map $\Psi:\mathcal B_n\to\mathcal L_n$.

\subsection{The bijection}
\label{subsec:balanced-tree-bijection}

\begin{theorem}
\label{thm:balanced-tree-bijection}
For every $n\geq0$, the maps $\Phi:\mathcal L_n\to\mathcal B_n$ and $\Psi:\mathcal B_n\to\mathcal L_n$ are mutually inverse.
\end{theorem}

\begin{proof}
Let $T^{(\ell)}\in\mathcal L_n$, and list the node types of the vertices of $T$ in preorder as $(\gamma_1,\ldots,\gamma_{n+1})$.
Let $i$ be the position of $\ell$ in this list, so that $\gamma_i=\varepsilon$.
By Eq.~\eqref{eq:Phi}, $w=\Phi(T^{(\ell)})$ is $(\gamma_{i+1},\ldots,\gamma_{n+1},\gamma_1,\ldots,\gamma_{i-1})$.
A direct check shows that the cyclic shift $\widehat w_\rho$ with $\rho=n+1-i$ is
\begin{equation*}
    \widehat w_\rho=(\gamma_1,\ldots,\gamma_{i-1},\varepsilon,\gamma_{i+1},\ldots,\gamma_{n+1}),
\end{equation*}
in which the distinguished occurrence of $\varepsilon$ is at position $i$.
Thus, $\widehat w_\rho$ is the preorder list of $T$, with the distinguished occurrence of $\varepsilon$ at the position of $\ell$.

We claim that $\widehat w_\rho$ is good.
Apply the insertion rule to $\gamma_1,\ldots,\gamma_{n+1}$.
The preorder traversal of $T$ is exactly the order obtained by always filling the first open slot: after a vertex is inserted, its child slots are placed before all previously remaining open slots.
Thus, by induction, immediately before the $j$th insertion, the first open slot is precisely the slot occupied by the $j$th vertex of $T$ in preorder.
Hence, all $n+1$ insertions can be carried out, and they reconstruct $T$.
By Lemma~\ref{lem:open-slots}, the number of open slots after the $k$th insertion is $h_k$.
For $k\leq n$, this number is positive, since the $(k+1)$st insertion can be carried out.
Thus, $\widehat w_\rho$ is good.

By the uniqueness in Lemma~\ref{lem:cycle}, $\rho=\rho_0$, so $\widehat w_\rho$ is the cyclic shift used in the construction of $\Psi(w)$.
As shown above, applying the insertion rule to it reconstructs $T$.
The distinguished occurrence of $\varepsilon$, at position $i$, is carried by $\ell$.
Therefore $\Psi(\Phi(T^{(\ell)}))=T^{(\ell)}$.

Conversely, let $w=(\beta_1,\ldots,\beta_n)\in\mathcal B_n$, and let $\Psi(w)=T^{(\ell)}$.
By the construction of $\Psi$, the preorder list of the node types of $T$ is $\widehat w_{\rho_0}$, and $\ell$ is the vertex carrying the distinguished occurrence of $\varepsilon$.
By Eq.~\eqref{eq:Phi}, $\Phi(T^{(\ell)})$ is obtained by reading this list cyclically, starting immediately after the distinguished occurrence of $\varepsilon$, and deleting that occurrence.
Since $\widehat w_{\rho_0}$ is a cyclic shift of $\widehat w=(\beta_1,\ldots,\beta_n,\varepsilon)$, this gives $(\beta_1,\ldots,\beta_n)=w$.
Therefore $\Phi(\Psi(w))=w$.
\end{proof}

Combining Theorem~\ref{thm:balanced-tree-bijection} with Lemma~\ref{lem:balanced-word-count}, we obtain the following.

\begin{corollary}
\label{cor:leaf-pointed-count}
For every $n\geq0$,
\begin{equation*}
    |\mathcal L_n|=|\mathcal B_n|=[z^n]A(z)^n.
\end{equation*}
\end{corollary}

\section{Identification with the gamma ratio}
\label{sec:Identification with the Gamma ratio}

In this section, we evaluate the coefficient $[z^n]A(z)^n$ of Corollary~\ref{cor:leaf-pointed-count} and thereby complete the proof of Theorem~\ref{thm:intro-main}.
The combinatorial construction enters only through Corollary~\ref{cor:leaf-pointed-count}; the computation itself uses only the algebraic equation~\eqref{eq:C} for $C(z)$ and the relation~\eqref{eq:A}.
In Sec.~\ref{subsec:coefficient-extraction}, we carry out this evaluation by changing variables in a formal residue
and evaluating a beta integral.
In Sec.~\ref{subsec:consequences}, we derive three consequences: the counting series $F(x)$ is
$\mathbb N$-algebraic, the generating function of the factorial
ratio~\eqref{eq:bober1st} is also $\mathbb N$-algebraic, and $3^n\mid a_n$ whenever $3\nmid n$.

\subsection{Coefficient evaluation}
\label{subsec:coefficient-extraction}

\begin{proof}[Proof of Theorem~\ref{thm:intro-main}]
By Corollary~\ref{cor:leaf-pointed-count}, $|\mathcal L_n|=b_n$, where
\begin{equation*}
    b_n:=|\mathcal B_n|=[z^n]A(z)^n.
\end{equation*}
For $n=0$, both $b_0$ and the right-hand side of Eq.~\eqref{eq:A347855} equal $1$, so we assume $n\geq1$.

To evaluate $b_n$, we first make a change of variable
motivated by a symmetry of the algebraic curve
defined by Eq.~\eqref{eq:C}.
The involution $(z,C)\mapsto(z^{-1},z^2C)$ preserves the curve and leaves both $zC$ and $z/(1+z)^2$ unchanged.
We therefore introduce
\[
    \omega:=zC(z),\qquad u:=\frac{z}{(1+z)^2}.
\]

Put
\begin{equation*}
    \Delta(\omega)=1+6\omega-3\omega^2.
\end{equation*}
Multiplying Eq.~\eqref{eq:C} by $z$ and rearranging gives
\begin{equation}
\label{eq:omega-relation}
    \omega(1-\omega)(1+z)^2=z\Delta(\omega),
    \qquad\text{that is,}\qquad
    u=\frac{z}{(1+z)^2}=\frac{\omega(1-\omega)}{\Delta(\omega)}.
\end{equation}
Since $C(0)=1$, we have $\omega=z+O(z^2)$.
Hence $z$ is a formal power series in $\omega$ with $z=\omega+O(\omega^2)$, and every formal Laurent series in $z$ can be re-expanded as a formal Laurent series in $\omega$.
All square roots below denote formal power series with constant term $1$.
From the two expressions for $u$, we have $1-4u=\bigl((1-z)/(1+z)\bigr)^2=(1+\omega)^2/\Delta(\omega)$, and hence
\begin{equation}
\label{eq:sqrt-1-4u}
    \sqrt{1-4u}=\frac{1-z}{1+z}=\frac{1+\omega}{\sqrt{\Delta(\omega)}}.
\end{equation}
Since $A(z)=(1+z)^4C(z)=(1+z)^4\omega/z$, Eq.~\eqref{eq:omega-relation} gives
\begin{equation}
\label{eq:A-over-z}
    \frac{A(z)}{z}=\frac{\Delta(\omega)^2}{\omega(1-\omega)^2}.
\end{equation}
Taking logarithmic derivatives of $u$ with respect to $z$ and to $\omega$, we obtain
\begin{equation*}
    \frac{1}{u}\frac{du}{dz}=\frac{1-z}{z(1+z)},
    \qquad
    \frac{1}{u}\frac{du}{d\omega}=\frac{(1+\omega)(1-3\omega)}{\omega(1-\omega)\Delta(\omega)}.
\end{equation*}
Dividing the second identity by the first and using Eq.~\eqref{eq:sqrt-1-4u} yields
\begin{equation}
\label{eq:dz-domega}
    \frac{1}{z}\frac{dz}{d\omega}=\frac{1-3\omega}{\omega(1-\omega)\sqrt{\Delta(\omega)}}.
\end{equation}

The coefficient $b_n$ has the formal-residue representation
\begin{equation}
\label{eq:cn-omega}
    b_n
    =\operatorname*{Res}_{z=0}
    \left(\frac{A(z)}{z}\right)^n\frac{dz}{z}
    =\operatorname*{Res}_{\omega=0}
    \left(\frac{A(z)}{z}\right)^n
    \frac{1}{z}\frac{dz}{d\omega}\,d\omega
    =[\omega^n]
    \frac{(1-3\omega)\Delta(\omega)^{2n-1/2}}
    {(1-\omega)^{2n+1}},
\end{equation}
where the second equality follows from the change-of-variable
rule for formal residues with $z=\omega+O(\omega^2)$,
and the last from Eqs.~\eqref{eq:A-over-z}
and~\eqref{eq:dz-domega}.

To evaluate the coefficient in Eq.~\eqref{eq:cn-omega}, consider the quadratic polynomial
\[
    P_\omega(t)
    =t(1-t)+\omega(1+t+t^2)
    =-(1-\omega)t^2+(1+\omega)t+\omega,
\]
whose discriminant is precisely $\Delta(\omega)$.
Its two roots are
\[
    \alpha=\frac{1+\omega-\sqrt{\Delta(\omega)}}{2(1-\omega)},
    \qquad
    \beta=\frac{1+\omega+\sqrt{\Delta(\omega)}}{2(1-\omega)}.
\]

Consider the integral
\[
    I_n(\omega)
    =\int_\alpha^\beta (1-t)P_\omega(t)^{2n-1}\,dt,
\]
defined by evaluating a polynomial antiderivative at $\beta$ and $\alpha$ and taking their difference.
Since $P_\omega(t)=(1-\omega)(t-\alpha)(\beta-t)$, the change of variable $t=\alpha+(\beta-\alpha)s$ gives
\[
    I_n(\omega)
    =(1-\omega)^{2n-1}(\beta-\alpha)^{4n-1}
    \int_0^1
    \bigl(1-\alpha-(\beta-\alpha)s\bigr)
    s^{2n-1}(1-s)^{2n-1}\,ds.
\]
Since the weight $s^{2n-1}(1-s)^{2n-1}$ is symmetric under $s\mapsto 1-s$, we obtain
\begin{align*}
    I_n(\omega)
    &=(1-\omega)^{2n-1}(\beta-\alpha)^{4n-1}
    \left(1-\frac{\alpha+\beta}{2}\right)B(2n,2n)\\
    &=\frac{B(2n,2n)}{2}
    \frac{(1-3\omega)\Delta(\omega)^{2n-1/2}}
    {(1-\omega)^{2n+1}},
\end{align*}
where $B(\cdot,\cdot)$ denotes the beta function.
Hence,
\[
    b_n=\frac{2}{B(2n,2n)}[\omega^n]I_n(\omega).
\]

We now show that replacing the integration endpoints $\alpha$ and $\beta$ by $0$ and $1$, respectively, does not affect the coefficient of $\omega^n$.
By additivity of the integral, we have
\[
    I_n(\omega)
    -\int_0^1(1-t)P_\omega(t)^{2n-1}\,dt
    =
    -\int_0^\alpha(1-t)P_\omega(t)^{2n-1}\,dt
    +\int_1^\beta(1-t)P_\omega(t)^{2n-1}\,dt.
\]
Since $\alpha=O(\omega)$ and $\beta=1+O(\omega)$, setting $t=\alpha s$ and $t=1+(\beta-1)s$ in the two integrals on the right-hand side, respectively, gives
\[
    \int_0^\alpha(1-t)P_\omega(t)^{2n-1}\,dt
    =O(\omega^{2n}),
    \qquad
    \int_1^\beta(1-t)P_\omega(t)^{2n-1}\,dt
    =O(\omega^{2n}),
\]
where we have used $P_\omega(t)=O(\omega)$ after either change of variable.
Since $2n>n$ for $n\geq1$, it follows that
\[
    [\omega^n]I_n(\omega)
    =[\omega^n]\int_0^1(1-t)P_\omega(t)^{2n-1}\,dt.
\]

By the binomial theorem, we have
\begin{align*}
    b_n
    =\frac{2}{B(2n,2n)}\binom{2n-1}{n}
    \int_0^1
    (1-t)\{t(1-t)\}^{n-1}(1+t+t^2)^n\,dt
    =\binom{4n}{2n}\binom{2n}{n}p_n,
\end{align*}
where
\begin{equation}
    \label{eq:pn}
    p_n:=n\int_0^1 t^{n-1}(1-t^3)^n\,dt
    =\frac{n}{3}B\left(\frac{n}{3},n+1\right).
\end{equation}
Then, we arrive at
\begin{align}
    b_n = \frac{n}{3}\binom{4n}{2n}\binom{2n}{n}
    B\left(\frac{n}{3},n+1\right)
    = \frac{\Gamma(4n+1)\Gamma(1+n/3)}
    {\Gamma(2n+1)\Gamma(n+1)\Gamma(1+4n/3)}
    = a_n.
\end{align}
\end{proof}

\subsection{Algebraic and arithmetic consequences}
\label{subsec:consequences}

\begin{corollary}
\label{cor:F-N-algebraic}
The ordinary generating function $F(x)=\sum_{n\geq0}a_nx^n$ is $\mathbb N$-algebraic; in particular, it is algebraic over $\mathbb Q(x)$.
Moreover, if $T(x)$ is the formal power series satisfying $T=xA(T)$ and $T(0)=0$, then
\begin{equation}
\label{eq:F-log-derivative}
    F(x)=\frac{1}{1-xA'(T(x))}=\frac{xT'(x)}{T(x)}.
\end{equation}
\end{corollary}

\begin{proof}
Let $\mathcal{T}$ denote the class of $\mathcal{A}$-enriched plane trees.
Define the bivariate generating function
\[
    \widetilde{T}(x,y) = \sum_{\tau\in\mathcal{T}}
    x^{e(\tau)+1}y^{|\mathrm{Leaves}(\tau)|},
\]
so that $x$ marks vertices and $y$ marks leaves.
Splitting according to whether the root is a leaf, we obtain
\begin{equation}
\label{eq:leaf-marked-tree}
    \widetilde{T}(x,y)=x\bigl(y+A(\widetilde{T}(x,y))-1\bigr).
\end{equation}
Here $A(z)-1$ is the arity generating function of node types of nonzero arity, and the term $xy$ accounts for the one-vertex tree.
Setting $y=1$ gives $\widetilde{T}(x,1)=xA(\widetilde{T}(x,1))$.
Since $\widetilde{T}(0,1)=0$ by definition and this equation has a unique formal power series solution with zero constant term, we conclude that $\widetilde{T}(x,1)=T(x)$.

Differentiating with respect to $y$ marks one leaf.
Since a leaf-pointed tree of size $n$ has $n+1$ vertices, Theorem~\ref{thm:intro-main} gives
\begin{equation}
\label{eq:F-leaf-marking}
    \frac{\partial \widetilde{T}}{\partial y}(x,1)=\sum_{n\geq0}|\mathcal L_n|\,x^{n+1}=xF(x).
\end{equation}
Differentiating Eq.~\eqref{eq:leaf-marked-tree} with respect to $y$ and setting $y=1$, we obtain $F=1+xA'(T)F$, and hence the first expression in Eq.~\eqref{eq:F-log-derivative}.
This identity is the root decomposition of a leaf-pointed tree: either the root is the pointed leaf, or exactly one subtree of the root contains it.
Differentiating $T=xA(T)$ with respect to $x$ gives $T'=A(T)+xA'(T)T'$, so $\bigl(1-xA'(T)\bigr)T'=A(T)=T/x$, which yields the second expression.

To prove $\mathbb N$-algebraicity, we now exhibit an explicit proper positive system for $F-1$.
Let $\mathbf Y=(A_+,E_+,W_+,C_+)$, and write the proper positive system obtained from Eq.~\eqref{eq:local-system} by the substitution $E=1+E_+$, $W=1+W_+$, $C=1+C_+$, $A=1+A_+$, with its equations reordered accordingly, as
\begin{equation*}
    Y_i=\Pi_i(z,\mathbf Y),\qquad 1\leq i\leq4.
\end{equation*}
Each $\Pi_i$ has nonnegative integer coefficients, every monomial of $\Pi_i$ contains $z$, and $A=1+Y_1$.

We now substitute $z=\widetilde{T}(x,y)$.
Put $U_i(x,y)=Y_i(\widetilde{T}(x,y))$.
Since $A(\widetilde{T})-1=U_1$, Eq.~\eqref{eq:leaf-marked-tree} reads $\widetilde{T}=x(y+U_1)$, and therefore
\begin{equation*}
    U_i=\widetilde\Pi_i(x,y,\mathbf U),
    \qquad
    \widetilde\Pi_i(x,y,\mathbf u)=\Pi_i\bigl(x(y+u_1),\mathbf u\bigr).
\end{equation*}
Each $\widetilde\Pi_i$ has nonnegative integer coefficients, and every monomial of $\widetilde\Pi_i$ contains $x$.
Let $\bar U_i(x)=U_i(x,1)$ and $\dot U_i(x)=\partial_yU_i(x,1)$.
Setting $y=1$, and differentiating with respect to $y$ before setting $y=1$, we obtain
\begin{equation}
\label{eq:F-positive-system}
\begin{aligned}
    \bar U_i&=\widetilde\Pi_i(x,1,\bar{\mathbf U}),\\
    \dot U_i&=\frac{\partial\widetilde\Pi_i}{\partial y}(x,1,\bar{\mathbf U})
        +\sum_{j=1}^4\frac{\partial\widetilde\Pi_i}{\partial u_j}(x,1,\bar{\mathbf U})\,\dot U_j,
    \qquad 1\leq i\leq4.
\end{aligned}
\end{equation}
This is a polynomial system in eight unknowns with nonnegative integer coefficients.
Differentiation with respect to $y$ or $u_j$ does not remove the factor $x$ from any monomial of $\widetilde\Pi_i$.
Hence every monomial on the right-hand sides of Eq.~\eqref{eq:F-positive-system} contains $x$, and the system is proper.
The series $\bar U_i$ and $\dot U_i$ have zero constant terms and solve the system, so they form its canonical solution.
Finally, $\widetilde{T}=x(y+U_1)$ and Eq.~\eqref{eq:F-leaf-marking} give $xF=\partial_y\widetilde{T}(x,1)=x(1+\dot U_1)$, that is, $F=1+\dot U_1$.
Thus, $F-1$ is a component of the canonical solution of a proper positive system, and $F$ is $\mathbb N$-algebraic.
\end{proof}

\begin{lemma}
\label{lem:section}
Let $d\geq1$, and let $\sum_{n\geq0}\eta_nx^n$ be $\mathbb N$-algebraic.
Then $\sum_{m\geq0}\eta_{dm}t^m$ is $\mathbb N$-algebraic.
\end{lemma}

\begin{proof}
By \cite[Proposition~3.7]{BousquetMelou06Rational}, there is an unambiguous context-free language $\mathcal U$ over a finite alphabet $\Sigma$ that contains exactly $\eta_n$ words of length $n$ for every $n\geq1$.
Regard $\Sigma^d$ as a new finite alphabet, and let $\pi:(\Sigma^d)^*\to\Sigma^*$ be the homomorphism sending each letter of $\Sigma^d$ to the corresponding word of length $d$ over $\Sigma$.
A homomorphism is a gsm mapping, so $\pi^{-1}(\mathcal U)$ is an unambiguous context-free language~\cite[Theorem~7.4.2]{Harrison78Introduction}.
Since $\pi$ maps the words of length $m$ over $\Sigma^d$ bijectively onto the words of length $dm$ over $\Sigma$, the language $\pi^{-1}(\mathcal U)$ contains exactly $\eta_{dm}$ words of length $m$ for every $m\geq1$.
Since $\eta_0\in\mathbb N$, the series $\sum_{m\geq0}\eta_{dm}t^m$ is $\mathbb N$-algebraic by \cite[Proposition~3.7]{BousquetMelou06Rational}.
\end{proof}

\begin{corollary}
\label{cor:three-section}
The generating function
\begin{equation*}
    G(t)=\sum_{m\geq0}a_{3m}t^m=\sum_{m\geq0}\frac{(12m)!\,m!}{(6m)!\,(4m)!\,(3m)!}\,t^m
\end{equation*}
of the factorial ratio~\eqref{eq:bober1st}, that is, of the leaf-pointed trees whose size is divisible by three, regraded so that size $3m$ becomes $m$, is $\mathbb N$-algebraic.
\end{corollary}

\begin{proof}
Apply Lemma~\ref{lem:section} with $d=3$ to the $\mathbb N$-algebraic series $F(x)$ of Corollary~\ref{cor:F-N-algebraic}.
\end{proof}

\begin{corollary}
\label{cor:3n-divisibility}
If $3\nmid n$, then $3^n\mid a_n$.
\end{corollary}

\begin{proof}
We give a probabilistic interpretation of $p_n$ in Eq.~\eqref{eq:pn}.

Consider $4n$ distinct objects, consisting of $n$ white
objects and $3n$ red objects partitioned into $n$ triples.
Arrange these objects in a uniformly random order.
We claim that $p_n$ is the probability that every red
triple has at least one member preceding the first
white object.

To see this, assign independent uniform random variables
on $[0,1]$ to the $4n$ objects and arrange them in
decreasing order of their assigned values.
Let $T$ be the maximum of the values assigned to the white objects.
Then $T$ has density $nt^{n-1}$ on $[0,1]$.
Conditional on $T=t$, each red triple has at least one member with value greater than $t$ with probability $1-t^3$, independently of the other triples.
Integrating over $t$ proves the claim.

We now compute $p_n$ directly from the random permutation.
At each step, we examine the first remaining object.
If it is red, we remove its entire triple, preserving the relative order of the remaining objects.
Then, $p_n$ is the probability that all red triples are removed before a white object is encountered.

When $k$ red triples remain, the next object is uniformly
distributed among the $n+3k$ remaining objects.
Of these, $3k$ are red.
Thus
\begin{equation*}
    p_n=\prod_{k=1}^n\frac{3k}{n+3k}
    = \frac{3^n n!}{\prod_{k=1}^n (n+3k)}.
\end{equation*}
The factor $3^n$ in the numerator reflects the three
independent choices of the first member encountered
in each of the $n$ triples.

Consequently,
\begin{equation*}
    a_n\prod_{k=1}^n(n+3k)
    =3^n n!\binom{4n}{2n}\binom{2n}{n}.
\end{equation*}
Since $a_n$ is an integer by
Theorem~\ref{thm:intro-main} and every factor $n+3k$
is coprime to $3$ whenever $3\nmid n$, the result follows.
\end{proof}

\section{Concluding remarks}\label{sec:Discussion and outlook}

We have constructed a combinatorial model for the gamma-ratio sequence OEIS A347855 in terms of leaf-pointed enriched plane trees;
the term $a_n$ counts the trees with $n$ edges in the model.
The model is specified by finitely many local rules independent of the size of the objects.
This construction also implies the $\mathbb{N}$-algebraicity of the generating function of the sequence $(a_n)_{n\geqslant 0}$.

One aspect of $a_n$ that remains to be understood in terms of our trees is its divisibility property.
Although the probabilistic interpretation of $p_n$ accounts for the factor $3^n$ in the divisibility relation $3^n\mid a_n$ whenever $3\nmid n$, its connection with the structure of the leaf-pointed enriched plane trees remains unclear;
it is not apparent from our construction how to partition $\mathcal{L}_n$ into subsets of cardinality $3^n$ when $3 \nmid n$.
It would be interesting to explain this divisibility directly in terms of the structure of our trees, or to construct an alternative combinatorial model in which it is manifest.

A broader question, beyond the particular case of OEIS A347855, is whether the defining formulas of integral gamma-ratio and factorial-ratio sequences can systematically guide the construction of combinatorial objects and their local rules.


\clearpage
\appendix

\section{Arithmetic proofs of integrality and divisibility}
\label{app:An independent arithmetic route to bare integrality}

In this appendix, independently of the combinatorial construction, we prove that $a_n\in\mathbb{Z}$ for every $n\geq0$ and that $3^n\mid a_n$ whenever $3\nmid n$.
Although we give direct proofs here based on Legendre's formula and elementary residue-class counts, these results also follow from the more general results of Blanco G\'omez~\cite{Gomez26Supercongruences}.


Since
\begin{equation*}
    \frac{\Gamma(1+4n/3)}{\Gamma(1+n/3)}=\prod_{k=1}^n\Bigl(\frac n3+k\Bigr)=3^{-n}\prod_{k=1}^n(n+3k),
\end{equation*}
where an empty product is understood to be $1$,
we have
\begin{equation}
\label{eq:appendix-product-form}
    a_n=\frac{3^n\,(4n)!}{(2n)!\,n!\,\prod_{k=1}^n(n+3k)}.
\end{equation}

\begin{lemma}
\label{lem:appendix-residue-count}
Let $q\geq1$ be an integer coprime to $3$, and define
\begin{equation*}
    N_q(n)=\left|\{k\in\mathbb{Z}:1\leq k\leq n,\ q\mid n+3k\}\right|.
\end{equation*}
Then
\begin{equation*}
    N_q(n)\leq\Bigl\lfloor\frac{4n}{q}\Bigr\rfloor-\Bigl\lfloor\frac{2n}{q}\Bigr\rfloor-\Bigl\lfloor\frac{n}{q}\Bigr\rfloor.
\end{equation*}
\end{lemma}

\begin{proof}
Write $n=bq+r$ with $0\leq r<q$, and put $y=r/q$.
The condition $q\mid n+3k$ is equivalent to $r+3k=qs$ for some integer $s$.
Thus, instead of the indices $k$, we count the corresponding integers $s$.
Since $q$ is coprime to $3$, this determines $s$ modulo $3$.
Conversely, every integer $s$ in this residue class with $qs>r$ gives an integer $k=(qs-r)/3\geq1$; since $0\leq y<1$, the condition $qs>r$ is equivalent to $s\geq1$.
The condition $k\leq n$ is equivalent to $qs\leq r+3n=3bq+4r$, that is, $s\leq3b+4y$.
Hence $N_q(n)$ is the number of integers in one fixed residue class modulo $3$ among $1,2,\ldots,3b+\lfloor4y\rfloor$.

Each residue class modulo $3$ occurs exactly $b$ times among $1,\ldots,3b$.
Since $0\leq\lfloor4y\rfloor\leq3$, each residue class occurs at most once among the additional integers $3b+1,\ldots,3b+\lfloor4y\rfloor$.
Thus
\begin{equation*}
    N_q(n)\leq
    \begin{cases}
        b, & 0\leq y<\frac14,\\
        b+1, & \frac14\leq y<1.
    \end{cases}
\end{equation*}
On the other hand,
\begin{equation*}
    \Bigl\lfloor\frac{4n}{q}\Bigr\rfloor-\Bigl\lfloor\frac{2n}{q}\Bigr\rfloor-\Bigl\lfloor\frac{n}{q}\Bigr\rfloor=b+\lfloor4y\rfloor-\lfloor2y\rfloor.
\end{equation*}
The last two floor terms contribute $0,1,1,2$ on the intervals $[0,\frac14)$, $[\frac14,\frac12)$, $[\frac12,\frac34)$, $[\frac34,1)$, respectively.
In particular, they contribute at least $0$ for all $y$, and at least $1$ for $y\geq\frac14$.
This proves the lemma.
\end{proof}

\begin{theorem}
\label{thm:appendix-integrality}
For every $n\geq0$, $a_n\in\mathbb Z$.
Moreover, if $3\nmid n$, then $3^n\mid a_n$.
\end{theorem}

\begin{proof}
For a prime $p$, let $v_p$ denote the $p$-adic valuation on $\mathbb Q^\times$.
First suppose that $p\neq3$.
By Legendre's formula and Eq.~\eqref{eq:appendix-product-form},
\begin{equation*}
    v_p(a_n)=\sum_{e\geq1}\left(\Bigl\lfloor\frac{4n}{p^e}\Bigr\rfloor-\Bigl\lfloor\frac{2n}{p^e}\Bigr\rfloor-\Bigl\lfloor\frac{n}{p^e}\Bigr\rfloor-N_{p^e}(n)\right).
\end{equation*}
Every $p^e$ is coprime to $3$, so Lemma~\ref{lem:appendix-residue-count} shows that every summand is nonnegative, and hence $v_p(a_n)\geq0$.

Now consider the prime $3$.
If $3\nmid n$, then none of the factors $n+3k$ in Eq.~\eqref{eq:appendix-product-form} is divisible by $3$, and therefore
\begin{equation*}
    v_3(a_n)=n+v_3\!\left(\frac{(4n)!}{(2n)!\,n!}\right)\geq n,
\end{equation*}
since $(4n)!/\bigl((2n)!\,n!\bigr)=\binom{4n}{2n}(2n)!/n!$ is an integer.
If $n=3m$, then $a_{3m}$ is given by Eq.~\eqref{eq:bober1st}.
Using $v_3((3j)!)=j+v_3(j!)$ for $j=4m,2m,m$, we obtain
\begin{equation*}
\begin{split}
    v_3(a_{3m})
    &=\bigl(4m+v_3((4m)!)\bigr)+v_3(m!)-\bigl(2m+v_3((2m)!)\bigr) -v_3((4m)!)-\bigl(m+v_3(m!)\bigr)\\
    &=m-v_3((2m)!).
\end{split}
\end{equation*}

For $m\geq1$, Legendre's formula gives
\begin{equation*}
    v_3((2m)!)=\sum_{e\geq1}\Bigl\lfloor\frac{2m}{3^e}\Bigr\rfloor<\sum_{e\geq1}\frac{2m}{3^e}=m,
\end{equation*}
so $v_3(a_{3m})\geq1$; the case $m=0$ is immediate.
Combining all primes gives both assertions.
\end{proof}

\noindent\textbf{Use of AI tools}
The authors used ChatGPT (OpenAI) and Claude (Anthropic) to assist with literature searches, mathematical arguments, and manuscript preparation.
The authors independently verified all proofs, mathematical details, and references and take full responsibility for the content of the paper.



\bibliographystyle{unsrt}
\bibliography{references}

@article{Bober09Factorial,
    author = {Bober, Jonathan W.},
    title = {Factorial ratios, hypergeometric series, and a family of step functions},
    journal = {Journal of the London Mathematical Society},
    volume = {79},
    number = {2},
    pages = {422-444},
    doi = {https://doi.org/10.1112/jlms/jdn078},
    url = {https://londmathsoc.onlinelibrary.wiley.com/doi/abs/10.1112/jlms/jdn078},
    eprint = {https://londmathsoc.onlinelibrary.wiley.com/doi/pdf/10.1112/jlms/jdn078},
    year = {2009}
}

@misc{Warnaar25Qrious,
      title={$q$-rious unimodality}, 
      author={S. Ole Warnaar and Wadim Zudilin},
      year={2025},
      eprint={2502.03993},
      archivePrefix={arXiv},
      primaryClass={math.NT},
      url={https://arxiv.org/abs/2502.03993}, 
      note = {\arxiv{2502.03993}},
}

@misc{OEIS_A347855,
  author       = {{OEIS Foundation Inc.}},
  title        = {Entry {A}347855 in {The On-Line Encyclopedia of Integer Sequences}},
  year         = {2026},
  howpublished = {\url{https://oeis.org/A347855}},
  note         = {Accessed: 2026-12-22}
}

@misc{OEIS_A295431,
  author       = {{OEIS Foundation Inc.}},
  title        = {Entry {A}295431 in {The On-Line Encyclopedia of Integer Sequences}},
  year         = {2026},
  howpublished = {\url{https://oeis.org/A295431}},
  note         = {Accessed: 2026-12-22}
}

@article{Beukers89Monodromy,
	author = {Beukers, F. and Heckman, G.},
	date = {1989/06/01},
	doi = {10.1007/BF01393900},
	id = {Beukers1989},
	isbn = {1432-1297},
	journal = {Inventiones mathematicae},
	number = {2},
	pages = {325--354},
	title = {Monodromy for the hypergeometric function {${}_nF_{n-1}$}},
	url = {https://doi.org/10.1007/BF01393900},
	volume = {95},
	year = {1989},
}

@article{Landau1900Sur,
     author = {Landau, Edm.},
     title = {Sur les conditions de divisibilit\'e d'un produit de factorielles par un autre},
     journal = {Nouvelles annales de math\'ematiques : journal des candidats aux \'ecoles polytechnique et normale},
     pages = {344--362},
     year = {1900},
     publisher = {Carilian-Goeury et Vor Dalmont},
     volume = {3e s{\'e}rie, 19},
     language = {fr},
     url = {https://www.numdam.org/item/NAM_1900_3_19__344_1/}
}

@article{Vasyunin02System,
	author = {Vasyunin, V.  I. },
	date = {2002/07/01},
	doi = {10.1023/A:1015331119128},
	id = {Vasyunin2002},
	isbn = {1573-8795},
	journal = {Journal of Mathematical Sciences},
	number = {5},
	pages = {2930--2943},
	title = {On a System of Step Functions},
	url = {https://doi.org/10.1023/A:1015331119128},
	volume = {110},
	year = {2002}
}

@misc{villegas07Integral,
      title={Integral ratios of factorials and algebraic hypergeometric functions}, 
      author={Fernando Rodriguez-Villegas},
      year={2007},
      eprint={math/0701362},
      archivePrefix={arXiv},
      primaryClass={math.NT},
      url={https://arxiv.org/abs/math/0701362}, 
      note = {\arxiv{math/0701362}},
}

@article{soundararajan22integral,
	author = {K.  Soundararajan},
	date = {2022/2/1},
	doi = {10.1215/00127094-2021-0017},
	journal = {Duke Mathematical Journal},
	journal1 = {Duke Mathematical Journal},
	journal2 = {Duke Mathematical Journal},
	number = {3},
	pages = {633--672 },
    eprint = {math/0701362},
	title = {Integral factorial ratios},
	url = {https://doi.org/10.1215/00127094-2021-0017},
	volume = {171},
	year = {2022}
}

@article{borisov08quotient,
    author  = {Borisov, Alexander},
    title   = {Quotient Singularities, Integer Ratios of
               Factorials, and the {R}iemann Hypothesis},
    journal = {International Mathematics Research Notices},
    volume  = {2008},
    pages   = {Art. ID rnn052},
    year    = {2008},
    doi     = {10.1093/imrn/rnn052}
}

@article{dvoretzky1947problem,
  author  = {Aryeh Dvoretzky and Theodore Motzkin},
  title   = {A Problem of Arrangements},
  journal = {Duke Mathematical Journal},
  volume  = {14},
  year    = {1947},
  pages   = {305--313},
}

@misc{gheorghiciuc20supercatalan,
      title={Super-{Catalan} Numbers of the Third and Fourth Kind}, 
      author={Irina Gheorghiciuc and Gidon Orelowitz},
      year={2020},
      eprint={2008.00133},
      archivePrefix={arXiv},
      primaryClass={math.CO},
      url={https://arxiv.org/abs/2008.00133}, 
      note = {\arxiv{2008.00133}},
}

@book{Flajolet09Analytic,
    place={Cambridge},
    title={Analytic Combinatorics},
    publisher={Cambridge University Press},
    author={Flajolet, Philippe and Sedgewick, Robert},
    year={2009}
}

@article{Barcucci26random,
   title={Random Generation of {$k$}-coloured {Motzkin} Paths},
   volume={445},
   ISSN={2075-2180},
   url={http://dx.doi.org/10.4204/EPTCS.445.2},
   DOI={10.4204/eptcs.445.2},
   journal={Electronic Proceedings in Theoretical Computer Science},
   publisher={Open Publishing Association},
   author={Barcucci, Elena and Bernini, Antonio and Bilotta, Stefano and Pinzani, Renzo},
   year={2026},
   month=jun, pages={10--15} }

@inproceedings{BousquetMelou06Rational,
    author    = {Bousquet-M{\'e}lou, Mireille},
    title     = {Rational and algebraic series
                 in combinatorial enumeration},
    booktitle = {Proceedings of the International Congress
                 of Mathematicians, Madrid 2006},
    volume    = {III},
    pages     = {789--826},
    publisher = {European Mathematical Society},
    address   = {Z{\"u}rich},
    year      = {2006},
    doi       = {10.4171/022-3/40}
}

@article{sapounakis2005counting,
  title={Counting peaks and valleys in $ k $-colored {Motzkin} paths},
  author={Sapounakis, Aristidis and Tsikouras, Panagiotis},
  journal={The Electronic Journal of Combinatorics},
  volume  = {12},
  number  = {1},
  pages   = {R16},
  note    = {\doi{10.37236/1913}},
  year={2005}
}

@article{sapounakis2004k,
  title={On $k$-colored {Motzkin} words},
  author={Sapounakis, Aristidis and Tsikouras, Panagiotis},
  journal = {Journal of Integer Sequences},
  volume={7},
  pages   = {Article 04.2.5},
  year={2004}
}

@book{Harrison78Introduction,
  author    = {Michael A. Harrison},
  title     = {Introduction to Formal Language Theory},
  publisher = {Addison-Wesley},
  year      = {1978}
}

@misc{Bala16Some,
  author = {Peter Bala},
  title  = {Some integer ratios of factorials},
  year   = {2016},
  month  = aug,
  note   = {Note linked from OEIS {A}276098, \url{https://oeis.org/A276098/a276098.pdf}}
}

@misc{Gomez26Supercongruences,
  author       = {Blanco Gómez, Roberto},
  title        = {Supercongruences modulo $p^{3k}$ and integrality for
                   factorial ratios with fractional arguments, with
                   proofs of conjectures of {P. Bala}
                  },
  month        = oct,
  year         = 2026,
  publisher    = {Zenodo},
  doi          = {10.5281/zenodo.23426707},
  note         = {\doi{10.5281/zenodo.23426707}},
  url          = {https://doi.org/10.5281/zenodo.23426707},
}
\end{document}